\documentclass[12pt]{amsart}

\usepackage{amsmath,amssymb,amsthm}
\usepackage{mathtools}
\usepackage[margin=2.5cm,marginpar=2.5cm]{geometry}
\usepackage{enumitem}
\setlist[enumerate]{label=\textup{(\arabic*)}}
\usepackage{tikz}
\usetikzlibrary{arrows.meta,decorations.markings,decorations.pathreplacing,calc}
\usepackage[colorlinks=true,linkcolor=blue,citecolor=blue,urlcolor=blue,hypertexnames=false]{hyperref}

\numberwithin{equation}{section}
\newtheorem{thm}{Theorem}[section]
\newtheorem{prop}[thm]{Proposition}
\newtheorem{lem}[thm]{Lemma}
\newtheorem{cor}[thm]{Corollary}
\theoremstyle{definition}
\newtheorem{defn}[thm]{Definition}

\theoremstyle{remark}

\newcommand{\Z}{\mathbb{Z}}
\newcommand{\Q}{\mathbb{Q}}
\newcommand{\R}{\mathbb{R}}
\newcommand{\G}{\mathcal{G}}
\newcommand{\tr}{\operatorname{tr}}
\newcommand{\Stab}{\operatorname{Stab}}
\newcommand{\fl}[1]{\left\lfloor #1\right\rfloor}

\title{Free-by-cyclic groups are not quasi-isometrically rigid}

\author{Hoang Thanh Nguyen}
\address{Department of Mathematics, FPT University, Da Nang, Vietnam}
\email{hoangnt63@fe.edu.vn}


\date{\today}

\begin{document}

\begin{abstract}
We show that free-by-cyclic groups are not quasi-isometrically rigid. For every $d\ge1$, and also in the exponential case, we construct a finitely presented torsion-free group that is quasi-isometric to a free-by-cyclic group whose monodromy grows polynomially of degree $d$, respectively exponentially, but is not virtually free-by-cyclic. The examples are built from admissible groups in the sense of Croke and Kleiner. The main tools are an obstruction to being virtually free-by-cyclic, and a fiber-preserving quasi-isometry constructed from a quasimorphism on a free group.
\end{abstract}

\maketitle

\section{Introduction}\label{sec:intro}

Quasi-isometric rigidity is a central theme in geometric group theory. Following Gromov~\cite{Gro93}, a class $\mathcal C$ of finitely generated groups is \emph{quasi-isometrically rigid} if every finitely generated group quasi-isometric to a member of $\mathcal C$ is virtually isomorphic to a member of $\mathcal C$. Here two groups $\Gamma_1,\Gamma_2$ are \emph{virtually isomorphic} if there are finite-index subgroups $H_i\le \Gamma_i$ and finite normal subgroups $K_i\trianglelefteq H_i$ with $H_1/K_1\cong H_2/K_2$.

A \emph{free-by-cyclic group} is a semidirect product $F\rtimes_\varphi\Z$, where $F$ is a finitely generated free group and $\varphi\in\operatorname{Aut}(F)$. Whether the class of free-by-cyclic groups is quasi-isometrically rigid is an open question, see \cite[Problem~3.2]{AIM}. We show that the answer is negative in general.

\begin{thm}\label{thm:main}
The class of free-by-cyclic groups is not quasi-isometrically rigid. More precisely, for every integer $d\ge1$ there are a free-by-cyclic group $G=F\rtimes_\varphi\Z$, with the outer class of $\varphi$ growing polynomially of degree $d$, and a finitely presented torsion-free group $G'$, such that $G'$ is quasi-isometric to $G$ but is not virtually isomorphic to any free-by-cyclic group. The same holds with $\varphi$ growing exponentially.
\end{thm}

Free-by-cyclic groups generalize fundamental groups of compact $3$-manifolds with nonempty boundary that fiber over the circle. Quasi-isometric rigidity is well understood for $3$-manifold groups (see \cite{KL97,HL26}), and Margolis and the author showed that the class of extended admissible groups, a class of groups generalizing $3$-manifold groups and Croke-Kleiner admissible groups, is quasi-isometrically rigid \cite{MN26}. We look for counterexamples among the \emph{admissible groups} of Croke and Kleiner \cite{CK02}, since they leave more room than $3$-manifold groups. The starting point is the regluing theorem of Dao and the author \cite[Theorem~1.3]{DaoNguyen25}, which says that changing the gluing maps of an admissible graph of groups does not change the quasi-isometry type of its fundamental group (Proposition~\ref{prop:equivariant} gives an independent proof in the case used here). It therefore suffices to consider the simplest admissible groups, namely graphs of groups with one vertex group $F\times\Z$ and one loop, whose gluing map is given by a matrix in $\mathrm{GL}_2(\Z)$, and to choose two matrices $A$ and $B$ such that the HNN extension defined by $A$ is free-by-cyclic and the one defined by $B$ is not virtually free-by-cyclic.

Our first result is a criterion for an admissible group not to be virtually free-by-cyclic. It is stated in terms of a numerical condition on the gluing data, called slope-dominance (Definition~\ref{defn:dominant}). Slope-dominance is modelled on the obstruction of Luecke and Wu for graph manifolds \cite[Theorem~3.2]{LW97}.

\begin{thm}[Theorem~\ref{thm:euler}]\label{thm:intro-euler}
Let $G$ be the fundamental group of a clean admissible graph of groups in which every vertex is slope-dominant. Then $G$ is not virtually isomorphic to any free-by-cyclic group.
\end{thm}

With this criterion, the case $d=1$ is a direct application. Let $V=F(b_1,b_2,x)\times\langle t\rangle$, with edge subgroups $\langle[b_1,b_2]\rangle\times\langle t\rangle$ and $\langle x\rangle\times\langle t\rangle$. For a suitable matrix $A_1$, the HNN extension $G_{A_1}$ is the mapping torus of the automorphism $b_i\mapsto b_i$, $s\mapsto[b_1,b_2]s$ of $F(b_1,b_2,s)$ (see Proposition~\ref{prop:Gk}). For $B=\tau A_1$, where $\tau$ is a shear along the fiber, the vertex of $G_B$ is slope-dominant, so $G_B$ is not virtually free-by-cyclic by Theorem~\ref{thm:intro-euler}, and $G_B$ is quasi-isometric to $G_{A_1}$ by the regluing theorem (Proposition~\ref{prop:mainA}). 

The monodromy of $G_{A_1}$ grows linearly. We use $G_{A_1}$ and $G_B$ as building blocks to construct examples whose monodromy grows polynomially of any degree $d>1$, or exponentially. This is done in Sections~\ref{sec:amalgam}, \ref{sec:shear} and~\ref{sec:growth}.

Our examples contain subgroups isomorphic to $\Z^2$, so they do not address the hyperbolic case. Whether the class of hyperbolic free-by-cyclic groups is quasi-isometrically rigid remains open and has been asked explicitly by Kapovich in \cite[Section~4]{Kap14}.

The paper is organized as follows. Section~\ref{sec:prelim} recalls admissible groups and the transfer. Section~\ref{sec:euler} proves Theorem~\ref{thm:intro-euler}. Section~\ref{sec:proof} treats the case $d=1$. Section~\ref{sec:amalgam} contains the results on amalgams, Section~\ref{sec:shear} constructs the fiber-preserving quasi-isometry, and Section~\ref{sec:growth} proves Theorem~\ref{thm:main}.

\section{Preliminaries}\label{sec:prelim}

\subsection{Admissible groups}
We assume familiarity with Bass-Serre theory, see \cite{SW79}. However, to fix notation and terminology, we give some brief definitions. We first establish some terminology regarding graphs. A \emph{graph} $\Gamma$ consists of a set $V\Gamma$ of vertices, a set $E\Gamma$ of oriented edges, and maps $\iota,\tau:E\Gamma\to V\Gamma$. There is a fixed-point free involution $E\Gamma\to E\Gamma$, taking an edge $e\in E\Gamma$ such that $\iota e=v$ and $\tau e=w$ to an edge $\bar e$ satisfying $\iota \bar e=w$ and $\tau \bar e=v$. We also write $e_+$ and $e_-$ to denote $\tau e$ and $\iota e$ respectively. An \emph{unoriented edge} of $\Gamma$ is the pair $\{e,\bar e\}$. If $v$ is a vertex, we define $\mathrm{lk}(v)=\{e\in E\Gamma\mid e_-=v\}$.

\begin{defn}\label{defn:graph-of-groups}
A \emph{graph of groups} $\mathcal{G} = (\Gamma, \{G_{v}\}, \{G_{e} \}, \{\alpha_{e} \})$ consists of the following data.
\begin{enumerate}
    \item A graph $\Gamma$, called the \emph{underlying graph}.
    \item A group $G_{v}$ for each vertex $v \in V\Gamma$, called a \emph{vertex group}.
    \item A group $G_{e}$ for each edge $e \in E\Gamma$, called an \emph{edge group}, such that $G_{\bar e}=G_e$.
    \item An injective homomorphism $\alpha_{e} \colon G_{e} \to G_{e_-}$ for each $e \in E\Gamma$, called an \emph{edge map}.
\end{enumerate}
\end{defn}

Thus an edge $e$ from $v$ to $w$ gives two subgroups $\alpha_e(G_e)\le G_v$ and $\alpha_{\bar e}(G_e)\le G_w$, which are identified by the isomorphism $\alpha_{\bar e}\circ\alpha_e^{-1}\colon\alpha_e(G_e)\to\alpha_{\bar e}(G_e)$. This is the notation used in Definition~\ref{defn:admissible} below.

The \emph{fundamental group} $G=\pi_{1}(\mathcal G)$ of a graph of groups $\mathcal G$ is as defined in~\cite{SW79}. Via the construction of $G$, we will always view  vertex and edge groups of $\mathcal G$ as subgroups of $G$.

We first recall the definition of admissible group from \cite{CK02}.

\begin{defn}\label{defn:admissible}
A graph of groups $\G$ over a finite connected graph $\Gamma$ is \emph{admissible} if the following hold.
\begin{enumerate}[label=\textup{(A\arabic*)}]
\item\label{A1} $\Gamma$ has at least one edge, and every edge group is $\Z^2$.
\item\label{A2} Each vertex group $G_v$ has center $Z_v\cong\Z$, and $G_v/Z_v$ is a non-elementary hyperbolic group.
\item\label{A3} For each vertex $v$, oriented edges $e,e'$ with origin $v$, and $g\in G_v$, the subgroup $g\alpha_e(G_e)g^{-1}$ is commensurable with $\alpha_{e'}(G_{e'})$ if and only if $e=e'$ and $g\in\alpha_e(G_e)$.
\item\label{A4} For each edge $e$ with endpoints $v$ and $w$, the subgroup of $G_e$ generated by $\alpha_e^{-1}(Z_v)$ and $\alpha_{\bar e}^{-1}(Z_w)$ has finite index in $G_e$.
\end{enumerate}
A group is \emph{admissible} if it is the fundamental group of an admissible graph of groups.
\end{defn}

The following regluing theorem of Dao and the author is the starting point of this paper.

\begin{thm}[{\cite[Theorem~1.3]{DaoNguyen25}}]\label{thm:DN}
Let $\G$ and $\G'$ be admissible graphs of groups over the same graph $\Gamma$, with the same vertex groups and the same edge subgroups $\alpha_e(G_e)\le G_{v}$ for every oriented edge $e$ with origin $v$, so that $\G$ and $\G'$ differ only in their edge isomorphisms. Then $\pi_1\G$ and $\pi_1\G'$ are quasi-isometric.
\end{thm}

\begin{defn}\label{defn:clean}
An admissible graph of groups $\G$ is \emph{clean} if the following holds. 
\begin{itemize}
\item Each vertex group is $G_v=F_v\times\langle t_v\rangle$, where $F_v$ is a free group of rank at least $2$ and $t_v$ is a fixed generator of the center.
\item Each edge group is $\Z^2$.
\item For each oriented edge $e$ with origin $v$, the image $P_e:=\alpha_e(G_e)$ equals $\langle c_e\rangle\times\langle t_v\rangle$ for some element $c_e\in F_v$ that is not a proper power.
\end{itemize}
An admissible group is called \emph{clean} if it is the fundamental group of a clean admissible graph of groups.
\end{defn}

Let $T$ be the Bass--Serre tree of $\G$ and $G=\pi_1\G$. Fix the following choices.
\begin{itemize}
\item For every vertex $v$ of $\Gamma$, a base lift $\tilde v\in T$ with $\Stab(\tilde v)=G_v$.
\item For every oriented edge $e$ of $\Gamma$ with origin $v$ and terminus $w$, a lift $\tilde e$ with origin $\tilde v$ and $\Stab(\tilde e)=P_e$.
\end{itemize}
The terminus of $\tilde e$ is $h_e\tilde w$ for some $h_e\in G$. One may take $h_e=1$ for edges of a maximal tree. For the remaining edges, $h_e$ is the corresponding stable letter or its inverse, according to the orientation of $e$.
For each vertex $y=g\tilde v$ of $T$, define
$
z_y:=gt_vg^{-1}.
$
Since $t_v$ is central in $G_v$, this definition is independent
of the choice of $g$. Moreover, $z_y$ generates the center of
$\Stab(y)=gG_vg^{-1}$. We call $z_y$ the \emph{fiber} at $y$.
Now let $e$ be an oriented edge from $v$ to $w$. The fiber
at the terminal vertex $h_e\tilde w$ belongs to the edge
stabilizer
$
P_e=\langle c_e\rangle\times\langle t_v\rangle.
$
Hence there are unique integers $m_e,n_e\in\Z$ such that
\begin{equation}\label{eq:exponents}
h_e\,t_w\,h_e^{-1}=c_e^{\,m_e}t_v^{\,n_e}.
\end{equation}
The left-hand side is the fiber $z_{h_e\tilde w}$ at the terminus of $\tilde e$, so $m_e$ and $n_e$ do not depend on the choice of $h_e$. Indeed, if $h'_e\tilde w=h_e\tilde w$, then $h'_e=h_ek$ for some $k\in G_w$, and $h'_et_wh'^{-1}_e=h_et_wh_e^{-1}$ since $t_w$ is central in $G_w$. Moreover, by \ref{A3}, $\tilde e$ is the unique edge with origin $\tilde v$ and stabilizer $P_e$. Hence $m_e$ and $n_e$ depend only on $e$ and on the fixed generators $c_e$, $t_v$ and $t_w$.
In other words, $\binom{m_e}{n_e}$ is the coordinate vector of the fiber $h_e\,t_w\,h_e^{-1}$ in the basis $(c_e,t_v)$ of $P_e$. Condition~\ref{A4} of Definition~\ref{defn:admissible} is equivalent to $m_e\neq0$. More generally,
translating \eqref{eq:exponents} by any $g\in G$, we obtain
the following relation for every edge $g\tilde e$ of $T$.
\begin{equation}\label{eq:edge-relation}
z_{gh_e\tilde w}
=(gc_eg^{-1})^{m_e}\,z_{g\tilde v}^{\,n_e}
\quad\text{in }gP_eg^{-1}.
\end{equation}

\subsection{Transfer} In this subsection we recall the transfer, following \cite{Brown}, and include the short arguments for completeness. 

For a group $F$, recall that $H_1(F;\Z)\cong F^{\mathrm{ab}}$ \cite[Section~II.3]{Brown}, so that $H_1(F;\Q)\cong F^{\mathrm{ab}}\otimes\Q$ by the universal coefficient theorem. By the universal properties of the abelianization and of extension of scalars, $H_1(F;\Q)$ is the $\Q$-vector space generated by symbols $[g]$, for $g\in F$, subject to the relations $[gh]=[g]+[h]$ for $g,h\in F$.
If $F$ is free with basis $a_1,\dots,a_r$, then
$H_1(F;\Q)\cong\Q^r$, where $[g]$ corresponds to the
vector of exponent sums of $g$ in the generators
$a_1,\dots,a_r$. More generally, any homomorphism
$\chi \colon F \to V$ from $F$ to a $\Q$-vector space $V$ induces a
$\Q$-linear map
\[
\chi_*\colon H_1(F;\Q)\to V
\, \text{given by} \, 
\chi_*[g]=\chi(g).
\]

Let $\tilde F\le F$ be a subgroup of finite index $\ell$.
Choose representatives $g_1,\dots,g_\ell$ of the right
cosets, so that
$
F=\bigsqcup_{i=1}^\ell\tilde Fg_i.
$
For each $g\in F$ and $1\leq i\leq \ell$, there are unique
$\sigma_g(i)\in\{1,\dots,\ell\}$ and $h_i(g)\in\tilde F$
such that
\begin{equation}\label{eq:transfer-def}
g_i\,g=h_i(g)\,g_{\sigma_g(i)}.
\end{equation}
Since right multiplication by $g$ permutes the right
cosets, $\sigma_g$ is a permutation of
$\{1,\dots,\ell\}$.

Let $\Theta\colon F\to H_1(\tilde F;\Q)$ be given by $g \mapsto 
\sum_{i=1}^{\ell}[h_i(g)]\in H_1(\tilde F;\Q)$. We observe  that $\Theta\colon F\to H_1(\tilde F;\Q)$
is a homomorphism. Indeed, let $g,g'\in F$. Applying
\eqref{eq:transfer-def} twice, we obtain
$
g_i\,gg'=h_i(g)\,g_{\sigma_g(i)}\,g'
=h_i(g)\,h_{\sigma_g(i)}(g')\,
g_{\sigma_{g'}(\sigma_g(i))}.
$
On the other hand, by \eqref{eq:transfer-def}, we have $g_i (gg') = h_i(gg') g_{\sigma_{gg'}(i)}$.
Since $h_i(g)h_{\sigma_g(i)}(g')\in\tilde F$, and by the
uniqueness in \eqref{eq:transfer-def}, we have
$
h_i(gg')=h_i(g)\,h_{\sigma_g(i)}(g').
$
It follows that 
\[
\Theta(gg')
=\sum_i[h_i(g)]+\sum_i[h_{\sigma_g(i)}(g')]
=\Theta(g)+\Theta(g')
\]
where the second equality follows by reindexing the sum
using the permutation $\sigma_g$.  Thus $\Theta$ is a homomorphism. Since $H_1(F;\Q)$ is spanned by the symbols $[g]$ subject only to the relations $[gg']=[g]+[g']$, the map $\Theta$ induces a $\Q$-linear map $H_1(F;\Q)\to H_1(\tilde F;\Q)$ sending $[g]$ to $\Theta(g)$.

This map does not depend on the choice of representatives. Indeed, let $g'_i=k_ig_i$, with $k_i\in\tilde F$, be another
choice of representatives of the same right cosets.
The associated permutation $\sigma_g$ remains unchanged,
and
$
g'_i\,g
=k_i\,h_i(g)\,g_{\sigma_g(i)}
=\big(k_i\,h_i(g)\,k_{\sigma_g(i)}^{-1}\big)
g'_{\sigma_g(i)}.
$
Here the permutation is unchanged because $\tilde Fg'_i=\tilde Fg_i$ for every $i$, so right multiplication by $g$ sends the $i$-th coset to the $\sigma_g(i)$-th coset regardless of the representatives. The first equality is obtained by multiplying \eqref{eq:transfer-def} on the left by $k_i$, since $g'_ig=k_i(g_ig)$. The second equality follows by substituting $g_{\sigma_g(i)}=k_{\sigma_g(i)}^{-1}g'_{\sigma_g(i)}$. Moreover, the element $k_ih_i(g)k_{\sigma_g(i)}^{-1}$ lies in $\tilde F$, since $k_i$, $h_i(g)$ and $k_{\sigma_g(i)}$ all do.
By uniqueness in \eqref{eq:transfer-def}, the corresponding
elements for the new representatives are
$
h'_i(g)=k_ih_i(g)k_{\sigma_g(i)}^{-1}.
$
Consequently,
\[
\sum_i[h'_i(g)]
=\sum_i[h_i(g)]+\sum_i[k_i]
  -\sum_i[k_{\sigma_g(i)}]
=\sum_i[h_i(g)],
\]
since $\sigma_g$ is a permutation. This shows that the
transfer is independent of the choice of coset representatives.

\begin{defn}\label{defn:transfer}
 The \emph{transfer} from $F$ to $\tilde F$ is the
$\Q$-linear map
$
\tr\colon H_1(F;\Q)\to H_1(\tilde F;\Q)
$
defined on generators by
$
\tr[g]:=\sum_{i=1}^\ell[h_i(g)].
$
\end{defn}

This is the transfer of \cite[Section~III.9]{Brown}. Under the identification $H_1=(\cdot)^{\mathrm{ab}}\otimes\Q$, it is given by the classical formula of \cite[Exercise~III.9.2]{Brown}. For a cyclic subgroup, the transfer admits an explicit description in terms of the orbits of its action on the coset space.

\begin{lem}\label{lem:transfer}
Let $F$ be a group, $\tilde F\le F$ a subgroup of finite
index $\ell$, and $c\in F$. Choose representatives
$u_1,\dots,u_r$ of the double cosets
$\tilde F\backslash F/\langle c\rangle$. For each $j \in \{1, \ldots, r\}$,
let $p_j\geq1$ be the smallest positive integer such that
$u_jc^{p_j}u_j^{-1}\in\tilde F$. Then
\begin{enumerate}
\item\label{transfer:1}
$\sum_{j=1}^r p_j=\ell$, and
\item\label{transfer:2}
$\tr[c]=\sum_{j=1}^r[u_jc^{p_j}u_j^{-1}]$
in $H_1(\tilde F;\Q)$.
\end{enumerate}
\end{lem}

\begin{proof}
\ref{transfer:1}: 
Let $X:=\tilde F\backslash F$ be the set of right cosets of $\tilde F$ in $F$. We regard each right coset $\tilde F g$ as a single point of $X$.

The group $\langle c\rangle$ acts on the set
$\tilde F\backslash F$ of the $\ell$ right cosets by right
multiplication,
$
\tilde Fu\longmapsto\tilde Fuc.
$
The orbit of $\tilde Fu$ consists of the cosets
$\tilde Fuc^n$, $n\in\Z$, and corresponds precisely to
the double coset $\tilde Fu\langle c\rangle$. Thus the
orbits are in bijection with the double cosets, and
$\tilde Fu_1,\dots,\tilde Fu_r$ belong to pairwise distinct
orbits that together cover $\tilde F\backslash F$.

For a point $\tilde F g$ in $X$, its orbit is the subset $\mathcal{O}(\tilde F g) : = \{ \tilde F g c^n : n \in \Z \}$. We need to compute the size of $\mathcal{O}(\tilde F  u_j)$.

Fix $j \in \{1 , \ldots, r \}$. The set of integers $n$ such that
$u_jc^nu_j^{-1}\in\tilde F$ is a subgroup of $\Z$.
It is nontrivial since $\tilde F$ has finite index in $F$,
so some positive power of $u_jcu_j^{-1}$ belongs to
$\tilde F$. By the definition of $p_j$, this subgroup is
therefore $p_j\Z$. Consequently,
\[
\tilde Fu_jc^a=\tilde Fu_jc^b
\iff u_jc^{a-b}u_j^{-1}\in\tilde F
\iff p_j\mid a-b.
\]
It follows that $\mathcal{O}( \tilde F u_j)$ consists of exactly $p_j$ distinct points of $X$, i.e., $\mathcal{O}(\tilde F u_j) = \{ \tilde F u_j c^{i} : 0\le i<p_j\}$. As $X$ is a disjoint union of $\mathcal{O}(\tilde F u_j)$ and each $\mathcal{O}(\tilde F u_j)$ has $p_j$ elements, and the size of $X$ is $\ell$, it follows that $\sum_{j =1}^{r}p_j = \ell$.

\ref{transfer:2}:  Every point of $X$ is exactly one of the points $\tilde F u_j c^{l}$ with $1 \le j \le r$ and $0 \le l < p_j$. We define
\[
g_{j,l}:=u_jc^l,\qquad
1\leq j\leq r,\quad 0\leq l<p_j.
\] 
The elements $g_{j,l}$, with $1 \le j \le r$ and $0 \le l < p_j$, form 
a complete set of representatives of the right
cosets of $\tilde F$ in $F$. Since the transfer does not depend on the choice of representatives, we may use these
representatives to compute $\tr[c]$.
For $0\leq l<p_j-1$, we have
$
g_{j,l}c=g_{j,l+1},
$
so the corresponding element of $\tilde F$ in
\eqref{eq:transfer-def} is $1$, and hence its contribution
to the transfer is $[1]=0$. For $l=p_j-1$, we have
\[
g_{j,p_j-1}c
=u_jc^{p_j}
=\big(u_jc^{p_j}u_j^{-1}\big)g_{j,0},
\]
where $u_jc^{p_j}u_j^{-1}\in\tilde F$.
Thus the only possibly nonzero contribution from the orbit
corresponding to $u_j$ is
$[u_jc^{p_j}u_j^{-1}]$. Summing over all orbits gives
$
\tr[c]=\sum_{j=1}^r[u_jc^{p_j}u_j^{-1}],
$
as required.
\end{proof}

\begin{lem}\label{lem:edges-at-vertex}
Let $\G$ be a clean admissible graph of groups, and let $e$ be an oriented edge with origin $v$. The map $u\mapsto u\tilde e$ induces a bijection from $F_v/\langle c_e\rangle$ onto the set of edges of $T$ with origin $\tilde v$ in the $G$-orbit of $\tilde e$.
\end{lem}

\begin{proof}
An edge $g\tilde e$ has origin $\tilde v$ if and only if $g\in G_v$, and $g\tilde e=g'\tilde e$ if and only if $g^{-1}g'\in P_e$. Since $G_v=F_v\times\langle t_v\rangle$ and $t_v\in P_e$, the inclusion $F_v\to G_v$ induces a bijection $F_v/\langle c_e\rangle\to G_v/P_e$.
\end{proof}

\section{A slope-type obstruction to virtual fibering}\label{sec:euler}

In this section we give a criterion for a clean admissible group not to be virtually free-by-cyclic. The examples in Section~\ref{sec:proof} are built to satisfy it.

Let $\G$ be a clean admissible graph of groups, and let $G=\pi_1\G$. For a vertex $v$ of $\Gamma$, let $E(v)$ denote the set of oriented edges with origin $v$. A loop at $v$ contributes two elements of $E(v)$.

\begin{defn}\label{defn:dominant}
A vertex $v$ is \emph{slope-dominant} if there are rational numbers $(\lambda_e)_{e\in E(v)}$ such that
\begin{equation}\label{eq:relation}\tag{R}
\sum_{e\in E(v)}\lambda_e\,[c_e]=0\quad\text{in }H_1(F_v;\Q)
\end{equation}
and
\begin{equation}\label{eq:dominance}\tag{D}
\Big|\sum_{e\in E(v)}\lambda_e\frac{n_e}{m_e}\Big|\;>\;\sum_{e\in E(v)}\Big|\frac{\lambda_e}{m_e}\Big| .
\end{equation} where $m_e$ and $n_e$ are given by \eqref{eq:exponents}.
\end{defn}

The main result of this section is the following. 

\begin{thm}\label{thm:euler}
Suppose that every vertex of $\Gamma$ is slope-dominant. Then $G$ is not virtually isomorphic to any free-by-cyclic group.
\end{thm}

To prove Theorem~\ref{thm:euler} we need several results. Suppose that every vertex of $\Gamma$ is slope-dominant. Let $H\le G$ be a subgroup of finite index and $\phi\colon H\to\R$ a homomorphism.  For each vertex $y$ of $T$, since the subgroup
$H\cap\langle z_y\rangle$ has finite index in
$\langle z_y\rangle$,  let $a_y\geq1$ be the smallest
positive integer such that $z_y^{a_y}\in H$, and define
\[
\beta(y):=\frac{\phi(z_y^{a_y})}{a_y}\in\R.
\]

\begin{lem} \label{lem:beta_is_Hinvariant}
    The function $\beta \colon T \to \mathbb R$ is $H$--invariant, and it takes only finitely many values.
\end{lem}

\begin{proof}
 For $h\in H$, we have $z_{hy}=hz_yh^{-1}$, and hence
$
H\cap\langle z_{hy}\rangle
=h\big(H\cap\langle z_y\rangle\big)h^{-1}.
$
In particular, $a_{hy}=a_y$. Since $\phi$ is a homomorphism
with abelian image, it follows that
$$
\beta(hy)
=\frac{\phi(hz_y^{a_y}h^{-1})}{a_y}
=\frac{\phi(z_y^{a_y})}{a_y}
=\beta(y).
$$
Thus $\beta$ is $H$-invariant. Since $H$ has finite index
in $G$ and $G\backslash T$ is finite, the quotient
$H\backslash T$ is also finite. Consequently, $\beta$
takes only finitely many values.   
\end{proof}

To relate the values of $\beta$ at adjacent vertices,
consider an edge $g\tilde e$ of $T$, where $e$ is oriented
from $v$ to $w$. Recall that if $A$ is a finite-index subgroup of a
finitely generated free abelian group $P$, then any
homomorphism $A\to\R$ extends uniquely to a
$\Q$-linear map $\widehat\phi\colon P\otimes\Q\to\R$.
The intersection $H\cap gP_eg^{-1}$
has finite index in $gP_eg^{-1}\cong\Z^2$, and hence
the restriction of $\phi$ to this intersection extends
uniquely to a $\Q$-linear map
\[
\widehat\phi_{g\tilde e}\colon
gP_eg^{-1}\otimes\Q\to\R.
\]
Both fibers $z_{g\tilde v}$ and $z_{gh_e\tilde w}$
belong to $gP_eg^{-1}$. Moreover, for either of these
fibers $z_y$, we have
$z_y^{a_y}\in H\cap gP_eg^{-1}$, so
\[
\widehat\phi_{g\tilde e}(z_y)
=\frac{\phi(z_y^{a_y})}{a_y}
=\beta(y).
\]

\begin{lem} \label{lem:relate_beta}
\begin{equation}\label{eq:edge-beta}
\widehat\phi_{g\tilde e}(gc_eg^{-1})
=\frac{\beta(gh_e\tilde w)-n_e\beta(g\tilde v)}{m_e}.
\end{equation}    
\end{lem}

\begin{proof}
By \eqref{eq:edge-relation}, the fiber $z_{gh_e\tilde w}$ has coordinate vector $\binom{m_e}{n_e}$ in the basis $(gc_eg^{-1},z_{g\tilde v})$ of $gP_eg^{-1}$, and in this basis the linear map $\widehat\phi_{g\tilde e}$ is the row vector $\big(\widehat\phi_{g\tilde e}(gc_eg^{-1})\ \ \beta(g\tilde v)\big)$. Therefore
\[
\beta(gh_e\tilde w)
=\big(\widehat\phi_{g\tilde e}(gc_eg^{-1})\ \ \beta(g\tilde v)\big)\begin{pmatrix}m_e\\ n_e\end{pmatrix}
=m_e\,\widehat\phi_{g\tilde e}(gc_eg^{-1})+n_e\,\beta(g\tilde v),
\]
Since $m_e\neq0$, dividing both sides by $m_e$ we obtain the claim.
\end{proof}

Fix a vertex
$y=g\tilde v$ of $T$, and let
$
\tilde F:=F_v\cap g^{-1}Hg,
$
which is a finite-index subgroup of $F_v$. Let $\ell:=[F_v:\tilde F]$. Define
$\chi\colon\tilde F\to\R$ by
\[
\chi(u):=\phi(gug^{-1}).
\]
Then $\chi$ induces a $\Q$-linear map
\[
\chi_*\colon H_1(\tilde F;\Q)\to\R
\]
satisfying $\chi(u)=\chi_*[u]$ for all $u\in\tilde F$.

For each $e\in E(v)$, choose representatives
$u_{e,1},\dots,u_{e,r_e}\in F_v$ of the double cosets
$\tilde F\backslash F_v/\langle c_e\rangle$, and let
$p_{e,j}$ be the corresponding positive integers from
Lemma~\ref{lem:transfer}. Let $w$ be the terminus of $e$.

\begin{lem}\label{lem:balance}
For $e\in E(v)$ with terminus $w$ and $1\le j\le r_e$, let $y_{e,j}:=gu_{e,j}h_e\tilde w$. Then
    \begin{equation}\label{eq:balance}
\ell\,\beta(y)\sum_{e\in E(v)}\lambda_e\frac{n_e}{m_e}
=
\sum_{e\in E(v)}\sum_{j=1}^{r_e}
\frac{\lambda_ep_{e,j}}{m_e}\,\beta(y_{e,j}).
\end{equation}
\end{lem}

\begin{proof}
Each element $u_{e,j}c_e^{p_{e,j}}u_{e,j}^{-1}$ lies in $\tilde F$, so $\chi_*$ takes the value $\chi(u_{e,j}c_e^{p_{e,j}}u_{e,j}^{-1})$ on its class.
Hence condition~\ref{transfer:2} of Lemma~\ref{lem:transfer} gives $$\chi_*(\tr[c_e])=\sum_{j=1}^{r_e}\chi(u_{e,j}c_e^{p_{e,j}}u_{e,j}^{-1})$$ for every $e\in E(v)$. 

Hence 
\[
\sum_{e\in E(v)}\lambda_e
\sum_{j=1}^{r_e}
\chi(u_{e,j}c_e^{p_{e,j}}u_{e,j}^{-1})=
\chi_*\Big(\tr\Big(\sum_{e\in E(v)}
\lambda_e[c_e]\Big)\Big).
\]  by $\Q$-linearity of $\tr$ and $\chi_{*}$.

Since $\sum_e\lambda_e[c_e]=0$ by \eqref{eq:relation}, it follows that  
$$
\sum_{e\in E(v)}\lambda_e
\sum_{j=1}^{r_e}
\chi(u_{e,j}c_e^{p_{e,j}}u_{e,j}^{-1})= 0
$$
By Lemma~\ref{lem:edges-at-vertex}, each
$gu_{e,j}\tilde e$ is an edge of $T$ with origin
$gu_{e,j}\tilde v=y$ and terminus $y_{e,j}$.
Since
$
(gu_{e,j})c_e^{p_{e,j}}(gu_{e,j})^{-1}\in H,
$
which holds because $u_{e,j}c_e^{p_{e,j}}u_{e,j}^{-1}\in\tilde F\subseteq g^{-1}Hg$, the definition of $\chi$ and the $\Q$-linearity of
$\widehat\phi_{gu_{e,j}\tilde e}$ give
\[
\chi(u_{e,j}c_e^{p_{e,j}}u_{e,j}^{-1})
=
p_{e,j}\,
\widehat\phi_{gu_{e,j}\tilde e}
\big((gu_{e,j})c_e(gu_{e,j})^{-1}\big).
\]
Applying \eqref{eq:edge-beta} to the edges
$gu_{e,j}\tilde e$, that is, with $g$ replaced by $gu_{e,j}$, we obtain
\[ \sum_{e\in E(v)}\lambda_e
\sum_{j=1}^{r_e}
\chi(u_{e,j}c_e^{p_{e,j}}u_{e,j}^{-1}) = 
\sum_{e\in E(v)}\frac{\lambda_e}{m_e}
\sum_{j=1}^{r_e}p_{e,j}
\big(\beta(y_{e,j})-n_e\beta(y)\big)
\] and hence 
\[
\sum_{e\in E(v)}\frac{\lambda_e}{m_e}
\sum_{j=1}^{r_e}p_{e,j}
\big(\beta(y_{e,j})-n_e\beta(y)\big) = 0
\]
Here we used that the origin of $gu_{e,j}\tilde e$ is $gu_{e,j}\tilde v=y$, since $u_{e,j}\in F_v$ fixes $\tilde v$, and that its terminal vertex is $y_{e,j}$.
Since $\sum_{j=1}^{r_e}p_{e,j}=\ell$ for every
$e\in E(v)$, this simplifies to
$$
\ell\,\beta(y)\sum_{e\in E(v)}\lambda_e\frac{n_e}{m_e}
=
\sum_{e\in E(v)}\sum_{j=1}^{r_e}
\frac{\lambda_ep_{e,j}}{m_e}\,\beta(y_{e,j}).
$$
This proves the claim.
\end{proof}

\begin{prop}\label{prop:max-principle}
Suppose that every vertex of $\Gamma$ is slope-dominant. Let $H\le G$ be a subgroup of finite index and $\phi\colon H\to\R$ a homomorphism. Then $\phi(H\cap\langle z_y\rangle)=0$ for every vertex $y$ of the Bass--Serre tree $T$.
\end{prop}

\begin{proof}
By Lemma~\ref{lem:beta_is_Hinvariant} we may set
\[
\beta_{\max}:=\max_{y\in T}|\beta(y)|.
\]
We will show that $\beta_{\max}=0$.
 Choose a vertex $y$ such that
$|\beta(y)|=\beta_{\max}$. Taking absolute values in
\eqref{eq:balance} and using
$|\beta(y_{e,j})|\leq \beta_{\max}$, we obtain
\[
\ell\,\beta_{\max}\Big|\sum_{e\in E(v)}
\lambda_e\frac{n_e}{m_e}\Big|
\leq
\sum_{e\in E(v)}
\Big|\frac{\lambda_e}{m_e}\Big|
\sum_{j=1}^{r_e}p_{e,j}\beta_{\max}
=\ell\,\beta_{\max}\sum_{e\in E(v)}
\Big|\frac{\lambda_e}{m_e}\Big|.
\]
If $\beta_{\max}>0$, we may divide both sides by $\ell\,\beta_{\max}$, and obtain
\[
\Big|\sum_{e\in E(v)}\lambda_e\frac{n_e}{m_e}\Big|\le\sum_{e\in E(v)}\Big|\frac{\lambda_e}{m_e}\Big|,
\]
which contradicts the slope-dominance condition \eqref{eq:dominance} at $v$. Hence $\beta_{\max}=0$. Thus $\beta(y)=0$ for every vertex
$y$ of $T$. By the definition of $\beta$, we conclude
that
$
\phi(H\cap\langle z_y\rangle)=0
$
for every vertex $y$ of $T$.
\end{proof}

\begin{lem}\label{lem:Z2-kernel}
Suppose that every vertex of $\Gamma$ is slope-dominant.
\begin{enumerate}
    \item\label{lem:Z2-kernel1} For every finite-index subgroup $H\le G$ and every homomorphism $\phi\colon H\to\R$, the kernel of $\phi$ contains a subgroup isomorphic to $\Z^2$.
    \item\label{lem:Z2-kernel2} No finite-index subgroup of $G$ is isomorphic to $L\rtimes\Z$ with $L$ free.
\end{enumerate}
\end{lem}

\begin{proof}
\ref{lem:Z2-kernel1}: Fix a vertex $v$ and let $\tilde F:=F_v\cap H$, a free group of rank at least $2$. By Proposition~\ref{prop:max-principle} applied at $\tilde v$, there is $a\ge1$ with $z:=t_v^a\in H$ and $\phi(z)=0$. Choose $1\ne u\in[\tilde F,\tilde F]$, so $\phi(u)=0$. Since $z$ is central in $G_v$ and $\langle u\rangle\cap\langle t_v\rangle=1$, we get $\langle u,z\rangle\cong\Z^2$ inside $\ker\phi$.

\ref{lem:Z2-kernel2}: If $H\le G$ has finite index and $H\cong L\rtimes\Z$ with $L$ free, then the projection $H\to\Z\subset\R$ has kernel $L$, which contains $\Z^2$ by \ref{lem:Z2-kernel1}. This is impossible.
\end{proof}

We use the following criterion.

\begin{lem}\label{lem:no-fbc}
Let $P$ be a torsion-free group. Suppose that for every finite-index subgroup $H\le P$ and every homomorphism $\phi\colon H\to\R$, the kernel of $\phi$ contains a subgroup isomorphic to $\Z^2$. Then $P$ is not virtually isomorphic to any free-by-cyclic group.
\end{lem}

\begin{proof}
Suppose $P$ is virtually isomorphic to $K=F\rtimes\Z$ with $F$ free. Since $P$ and $K$ are torsion-free, some finite-index subgroup $H\le P$ is isomorphic to a finite-index subgroup $J\le K$. The projection $K\to\Z$ restricts to a homomorphism $J\to\Z$ whose kernel $J\cap F$ is free. Composing with $H\cong J$ gives a homomorphism $H\to\R$ with free kernel, contradicting the hypothesis.
\end{proof}

\begin{proof}[Proof of Theorem~\ref{thm:euler}]
The group $G$ is torsion-free, since every finite subgroup fixes a vertex of the Bass--Serre tree and the vertex groups $F_v\times\langle t_v\rangle$ are torsion-free. By part~\ref{lem:Z2-kernel1} of Lemma~\ref{lem:Z2-kernel}, $G$ satisfies the hypothesis of Lemma~\ref{lem:no-fbc}, and the theorem follows.
\end{proof}

\section{\texorpdfstring{The linear case}{The case d=1}}\label{sec:proof}

Throughout this section, let $F_V:=F(b_1,b_2,x)$, let $c:=[b_1,b_2]=b_1b_2b_1^{-1}b_2^{-1}$, and let $V:=F_V\times\langle t\rangle$. We identify the subgroups $P_c:=\langle c\rangle\times\langle t\rangle$ and $P_x:=\langle x\rangle\times\langle t\rangle$ of $V$ with $\Z^2$ via the isomorphisms
\[
\pi_c\begin{pmatrix}\theta\\ \sigma\end{pmatrix}:=c^\theta t^\sigma,
\qquad
\pi_x\begin{pmatrix}\alpha\\ \beta\end{pmatrix}:=x^\alpha t^\beta .
\]

\begin{defn}\label{defn:GA}
For $A\in\mathrm{GL}_2(\Z)$, let $\gamma_A:=\pi_c\circ A\circ\pi_x^{-1}\colon P_x\to P_c$, and let
\[
G_A:=\big\langle\, V,\ s\ \big|\ s\,p\,s^{-1}=\gamma_A(p)\ \text{ for all }p\in P_x\,\big\rangle
\]
be the corresponding HNN extension of $V$.
\end{defn}

Since $P_x=\langle x,t\rangle$, the defining relations of $G_A$ reduce to
\[
sxs^{-1}=\pi_c\Big(A\binom{1}{0}\Big),
\qquad
sts^{-1}=\pi_c\Big(A\binom{0}{1}\Big).
\]
Equivalently, $s^{-1}\pi_c(v)\,s=\pi_x(A^{-1}v)$ for $v\in\Z^2$. In particular, if $A^{-1}=(a_{ij})$, then
\[
s^{-1}ts=\pi_x\Big(A^{-1}\binom{0}{1}\Big)=x^{a_{12}}t^{a_{22}}.
\]

\begin{figure}[ht]
\centering
\begin{tikzpicture}[>=Stealth,scale=1.05]
  \draw[thick] (3,1.3) .. controls (2,1.3) and (1,0.7) .. (0,0.7)
     .. controls (-0.8,0.7) and (-1.2,1.35) .. (-2.2,1.35)
     .. controls (-3.3,1.35) and (-3.6,0.4) .. (-3.6,0)
     .. controls (-3.6,-0.4) and (-3.3,-1.35) .. (-2.2,-1.35)
     .. controls (-1.2,-1.35) and (-0.8,-0.7) .. (0,-0.7)
     .. controls (1,-0.7) and (2,-1.3) .. (3,-1.3);
  \draw[thick] (3,-0.3) .. controls (2.3,-0.3) and (2.1,0) .. (1.9,0)
     .. controls (2.1,0) and (2.3,0.3) .. (3,0.3);
  \draw[thick] (3,0.8) ellipse (0.16 and 0.5);
  \draw[thick] (3,-0.8) ellipse (0.16 and 0.5);
  \draw[thick] (-2.75,0.08) .. controls (-2.4,-0.3) and (-1.8,-0.3) .. (-1.45,0.08);
  \draw[thick] (-2.6,-0.05) .. controls (-2.35,0.2) and (-1.85,0.2) .. (-1.6,-0.05);
  \draw (-2.1,0) ellipse (0.95 and 0.62);
  \node[font=\small] at (-2.1,-0.82) {$b_1$};
  \draw (-2.1,0.14) .. controls (-2.25,0.5) and (-2.25,1.0) .. (-2.1,1.35);
  \draw[dashed] (-2.1,0.14) .. controls (-1.95,0.5) and (-1.95,1.0) .. (-2.1,1.35);
  \node[font=\small] at (-2.45,0.95) {$b_2$};
  \draw[very thick] (0,0.7) arc[start angle=90,end angle=270,x radius=0.2,y radius=0.7];
  \draw[very thick,dashed] (0,0.7) arc[start angle=90,end angle=-90,x radius=0.2,y radius=0.7];
  \node[font=\small] at (-0.42,0.1) {$c$};
  \node[font=\small] at (3.45,0.8) {$x$};
  \draw[->,thick] (3.05,1.38) .. controls (2.8,2.3) and (0.3,2.3) .. (0.05,0.8);
  \node[font=\small,fill=white,inner sep=1pt] at (1.55,1.95) {$s$, $A\colon P_x\to P_c$};
  \node[font=\small] at (-2.1,1.75) {$\Sigma$};
\end{tikzpicture}
\caption{A graph of spaces for the HNN extension $G_A$.}
\label{fig:surface}
\end{figure}
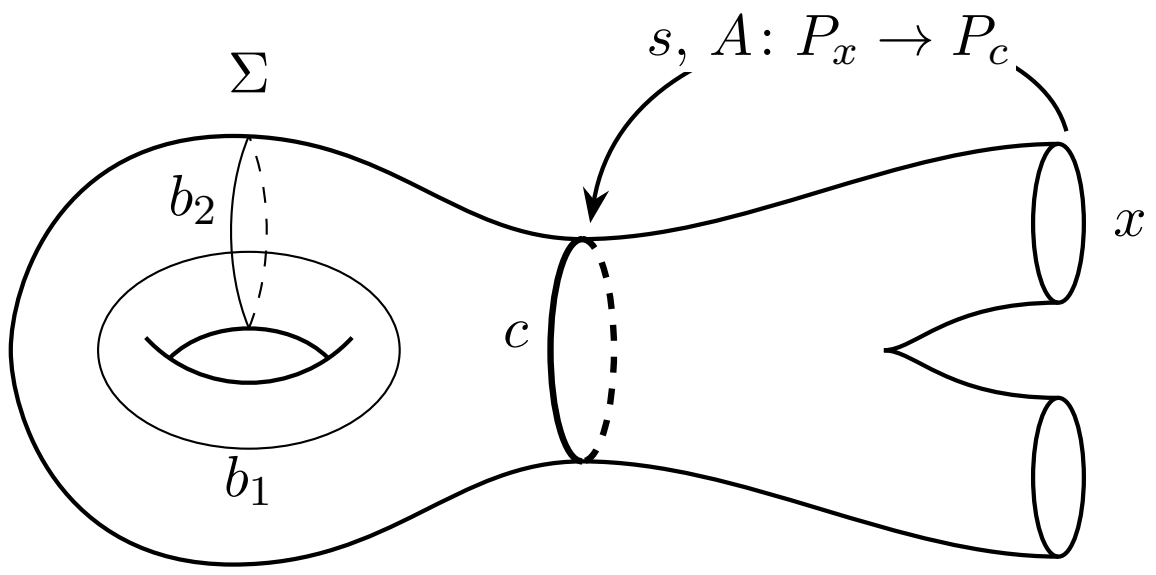

Figure~\ref{fig:surface} shows a topological model for $G_A$. Let $\Sigma$ be a compact surface of genus one with two boundary components, and identify $\pi_1\Sigma$ with $F_V$ so that $c$ is represented by a separating curve cutting off the handle and $x$ by a boundary curve. The model has vertex space $\Sigma\times S^1$ and one edge space $T^2\times[0,1]$, whose ends are glued to the tori $x\times S^1$ and $c\times S^1$ so that the induced isomorphism $P_x\to P_c$ is $\gamma_A$. We use the fact that $c$ is a commutator, so $c$ is trivial in $H_1(F_V;\Q)$.

Let $T$ be the Bass--Serre tree of $G_A$. Its vertices are the cosets $gV$ and its edges are the cosets $gP_c$, where $g\in G_A$. Since $gP_c\subseteq gV$ and $gP_cs=gsP_x\subseteq gsV$, the edge $gP_c$ joins $gV$ to $gsV$. We orient it from $gV$ to $gsV$, and call $gP_c$ and $gP_cs=gsP_x$ its \emph{initial side} and \emph{terminal side}. Its stabilizer is $gP_cg^{-1}$. Note that an edge is determined by the coset $gP_c$ and not by its origin. If $g'\in gV\setminus gP_c$, then $gP_c$ and $g'P_c$ are distinct edges with the same origin $gV$ and distinct termini $gsV\neq g'sV$, since $V\cap sVs^{-1}=P_c$.

An edge leaving $gV$ has initial side a coset of $P_c$ in $gV$, and an edge entering $gV$ has terminal side a coset of $P_x$ in $gV$. The edge entering through $gu'P_x$ is the edge $hP_c$ with $hP_cs=gu'P_x$, namely
\[
hP_c=gu'P_xs^{-1}=gu's^{-1}P_c .
\]
Since $V=F_V\times\langle t\rangle$ and $t$ lies in $P_c\cap P_x$, the inclusion $F_V\to V$ induces bijections $F_V/\langle c\rangle\to V/P_c$ and $F_V/\langle x\rangle\to V/P_x$, as in the proof of Lemma~\ref{lem:edges-at-vertex}. Hence the edges at $gV$ are
\begin{itemize}
\item the outgoing edges $guP_c$, with initial side $guP_c$ and stabilizer $guP_cu^{-1}g^{-1}$, where $u$ ranges over representatives of $F_V/\langle c\rangle$, and
\item the incoming edges $gu's^{-1}P_c$, with terminal side $gu'P_x$ and stabilizer $gu'P_xu'^{-1}g^{-1}$, where $u'$ ranges over representatives of $F_V/\langle x\rangle$.
\end{itemize}

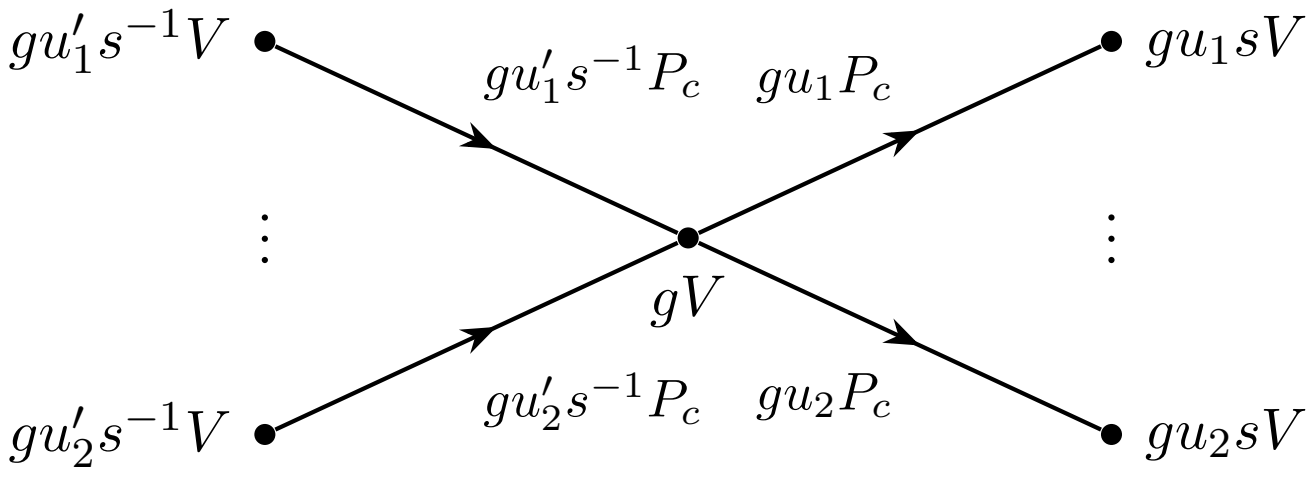
\begin{figure}[ht]
\centering
\begin{tikzpicture}[>=Stealth,
  vtx/.style={circle,fill,inner sep=1.4pt},
  mid arrow/.style={postaction={decorate},decoration={markings,mark=at position 0.55 with {\arrow{>}}}}]
  \node[vtx] (V) at (0,0) {};
  \node[font=\small,below=3pt] at (V) {$gV$};
  \node[vtx,label={[font=\small]right:$gu_1sV$}] (a1) at (2.8,1.3) {};
  \node[vtx,label={[font=\small]right:$gu_2sV$}] (a2) at (2.8,-1.3) {};
  \draw[thick,mid arrow] (V) -- (a1);
  \draw[thick,mid arrow] (V) -- (a2);
  \node[font=\footnotesize,anchor=south east] at (1.5,0.75) {$gu_1P_c$};
  \node[font=\footnotesize,anchor=north east] at (1.5,-0.75) {$gu_2P_c$};
  \node at (2.8,0.1) {$\vdots$};
  \node[vtx,label={[font=\small]left:$gu'_1s^{-1}V$}] (b1) at (-2.8,1.3) {};
  \node[vtx,label={[font=\small]left:$gu'_2s^{-1}V$}] (b2) at (-2.8,-1.3) {};
  \draw[thick,mid arrow] (b1) -- (V);
  \draw[thick,mid arrow] (b2) -- (V);
  \node[font=\footnotesize,anchor=south west] at (-1.5,0.75) {$gu'_1s^{-1}P_c$};
  \node[font=\footnotesize,anchor=north west] at (-1.5,-0.75) {$gu'_2s^{-1}P_c$};
  \node at (-2.8,0.1) {$\vdots$};
\end{tikzpicture}

\caption{The edges at a vertex $gV$ of the Bass--Serre tree of the HNN extension $G_A$ of Definition~\ref{defn:GA}.}
\label{fig:GA}
\end{figure}

See Figure~\ref{fig:GA}. In particular, the edges $P_c$ and $s^{-1}P_c$ at $V$ have stabilizers $P_c$ and $P_x$, respectively. The fiber at $V$ is $t$, and the fiber at $sV$ is
\[
sts^{-1}=\pi_c\Big(A\binom{0}{1}\Big),
\]
the element of $P_c$ whose coordinate vector is the second column of $A$.

\begin{lem}\label{lem:GA-admissible}
Let $A\in\mathrm{GL}_2(\Z)$ and write $A^{-1}=(a_{ij})$. If $a_{12}\neq0$, then $G_A$ is the fundamental group of a clean admissible graph of groups with one vertex and one loop.
\end{lem}

\begin{proof}
We are going to check conditions in Definition~\ref{defn:admissible}. Conditions \ref{A1} and \ref{A2} are clear since  $V/\langle t\rangle\cong F_3$. For \ref{A4}, the fibers $t=\pi_x\binom{0}{1}$ and $s^{-1}ts=\pi_x\binom{a_{12}}{a_{22}}$ generate a subgroup of index $|a_{12}|$ in $P_x$.

For \ref{A3}, let $\pi\colon V\to F_V$ be the projection. Since $t$ is central in $V$, we have $gP_cg^{-1}=\langle\pi(g)c\pi(g)^{-1}\rangle\times\langle t\rangle$ for $g\in V$, and similarly for $P_x$. The intersection of two such subgroups $A\times\langle t\rangle$ and $B\times\langle t\rangle$, with $A,B$ infinite cyclic, is $(A\cap B)\times\langle t\rangle$. Hence they are commensurable if and only if $A\cap B\neq1$. We use two facts about $F_V$. First, $\langle c\rangle$ and $\langle x\rangle$ are malnormal, since $c$ and $x$ are not proper powers. Second, no nontrivial power of $x$ is conjugate to a power of $c$, since $x$ is nonzero in $H_1(F_V;\Q)$ whereas the commutator $c = [b_1, b_2]$ is zero in $H_1(F_V;\Q)$. By the first fact, a conjugate $gP_cg^{-1}$ with $g\in V$ is commensurable with $P_c$ only when $\pi(g)\in\langle c\rangle$, that is, when $g\in P_c$, and similarly for $P_x$. By the second fact, no conjugate of $P_c$ is commensurable with $P_x$. These are exactly the requirements of \ref{A3}. Finally, $c$ and $x$ are not proper powers, so the graph of groups is clean.
\end{proof}

\subsection{\texorpdfstring{The free-by-cyclic groups $G_{A_k}$}{The free-by-cyclic groups G\_\{A\_k\}}}

We now choose $A$ so that $G_A$ is free-by-cyclic.  We first observe a restriction on $A$. Suppose that $\varphi\colon G_A\to\Z$ has free kernel. Then $\varphi(c)=0$, since $c$ is a commutator, and hence $\varphi(t)\neq0$, since otherwise $\langle c,t\rangle\cong\Z^2$ would lie in $\ker\varphi$. Applying $\varphi$ to $sts^{-1}=\pi_c\big(A\binom{0}{1}\big)$ gives $\varphi(t)=A_{22}\,\varphi(t)$, so the $(2,2)$-entry of $A$ equals $1$. For this reason, we are going to pick the following matrix.
For $k\in\Z \setminus\{0\}$, let
$
A_k:=\begin{pmatrix}1&-k\\0&1\end{pmatrix}.
$ We then have $
G_{A_k}=\big\langle V,s\mid sxs^{-1}=c,\ sts^{-1}=c^{-k}t\big\rangle $. 
Since $A_k^{-1}=\begin{pmatrix}1&k\\0&1\end{pmatrix}$, we have $s^{-1}ts=x^kt$. Lemma~\ref{lem:GA-admissible} shows that $G_{A_k}$ is a clean admissible group. The following proposition shows that it is also free-by-cyclic.

\begin{prop}\label{prop:Gk}
$G_{A_k}$ is the mapping torus of a linearly growing automorphism of $F_3$.
\end{prop}

\begin{proof}
Since $t$ commutes with $c$, the relation $sts^{-1}=c^{-k}t$ is equivalent to $tst^{-1}=c^ks$. Eliminating $x=s^{-1}cs$, we obtain
\[
G_{A_k}=\big\langle b_1,b_2,s,t\mid [t,b_1]=[t,b_2]=[t,s^{-1}cs]=1,\ tst^{-1}=c^ks\big\rangle .
\]
The relation $[t,s^{-1}cs]=1$ is redundant, since the others give
\[
t(s^{-1}cs)t^{-1}=s^{-1}c^{-k}\cdot c\cdot c^ks=s^{-1}cs.
\]
Hence $G_{A_k}\cong K\rtimes_{\varphi_k}\langle t\rangle$, where $K:=F(b_1,b_2,s)$ and $\varphi_k$ is the automorphism given by $b_i\mapsto b_i$ and $s\mapsto c^ks$. Since $\varphi_k$ fixes $c$, we have $\varphi_k^n(s)=c^{kn}s$. Thus every element of $K$ grows at most linearly under $\varphi_k$, while $c^{kn}s$ is cyclically reduced of length $4|k|n+1$. Hence $\varphi_k$ grows linearly.
\end{proof}

\subsection{\texorpdfstring{A regluing $G_B$ that is not virtually free-by-cyclic}{The regluing G\_B}}
Let $\tau$ be the automorphism of $P_c$ given by $\tau(c)=ct^{-1}$ and $\tau(t)=t$. We denote its matrix in the coordinates $\pi_c$ also by $\tau$, and set
$
B:=\tau A_1=\begin{pmatrix}1&0\\-1&1\end{pmatrix}\begin{pmatrix}1&-1\\0&1\end{pmatrix}=\begin{pmatrix}1&-1\\-1&2\end{pmatrix}.$
Then  $G_B$ has the following presentation.
$
G_B=\big\langle V,s\mid sxs^{-1}=ct^{-1},\ sts^{-1}=c^{-1}t^2\big\rangle .
$
Since $B^{-1}=\begin{pmatrix}2&1\\1&1\end{pmatrix}$, we have $s^{-1}ts=xt$, and Lemma~\ref{lem:GA-admissible} shows that $G_B$ is a clean admissible group. Moreover, $G_B$ is of type $F$ since it is a finite graph of groups whose vertex group $F_3\times\Z$ and edge group $\Z^2$ are of type $F$. 
By the discussion preceding the definition of $A_k$, $G_B$ is not free-by-cyclic, since $B_{22}=2$. Below, we show that $G_B$ is not even virtually isomorphic to a free-by-cyclic group.

\begin{lem}\label{lem:dominant}
The vertex of the graph of groups of $G_B$ is slope-dominant. In particular, $G_B$ is not virtually isomorphic to a free-by-cyclic group.
\end{lem}

\begin{proof}
The graph of groups of $G_B$ has one vertex $v$ and one loop, so $E(v)=\{e_c,e_x\}$ with $e_x=\bar e_c$, where the origin-side edge groups of $e_c$ and $e_x$ are $P_c$ and $P_x$. Thus $c_{e_c}=c$ and $c_{e_x}=x$. The edge $P_c$ of $T$ is a lift of $e_c$ from $V$ to $sV$, and the edge $s^{-1}P_c$, oriented from $V$ to $s^{-1}V$, is a lift of $e_x$. Hence $h_{e_c}=s$ and $h_{e_x}=s^{-1}$, and since $sts^{-1}=c^{-1}t^2$ and $s^{-1}ts=xt$, \eqref{eq:exponents} gives
\[
(m_{e_c},n_{e_c})=(-1,2),\qquad (m_{e_x},n_{e_x})=(1,1).
\]
Take $\lambda_{e_c}=1$ and $\lambda_{e_x}=0$ in Definition~\ref{defn:dominant}. Then \eqref{eq:relation} holds since $[c]=0$ in $H_1(F_V;\Q)$, and \eqref{eq:dominance} reads $|n_{e_c}/m_{e_c}|=2>1=|1/m_{e_c}|$. Hence $v$ is slope-dominant. The second assertion follows from Theorem~\ref{thm:euler}.
\end{proof}

\begin{prop}\label{prop:mainA}
Let $k\in\Z\setminus\{0\}$. Then $G_B$ is quasi-isometric to the free-by-cyclic group $G_{A_k}$, but $G_B$ is not virtually isomorphic to any free-by-cyclic group.
\end{prop}

\begin{proof}
By Proposition~\ref{prop:Gk}, $G_{A_k}$ is free-by-cyclic, and by Lemma~\ref{lem:dominant}, $G_B$ is not virtually free-by-cyclic. By Lemma~\ref{lem:GA-admissible}, $G_{A_k}$ and $G_B$ are clean admissible groups whose graphs of groups differ only in the edge isomorphism $P_x\to P_c$, given by $A_k$ and $B$, respectively. Hence they are quasi-isometric by Theorem~\ref{thm:DN}. For $k=1$, this also follows from Proposition~\ref{prop:equivariant} below, which does not use Theorem~\ref{thm:DN}.
\end{proof}

\section{Amalgams along a cyclic subgroup}\label{sec:amalgam}

The results of this section do not involve $G_{A_k}$ or $G_B$. The first produces quasi-isometries between amalgams along a cyclic subgroup, and the second computes the growth of the monodromy of an amalgam of two mapping tori along their stable letters. In Section~\ref{sec:growth} they are applied to amalgams of $G_{A_1}$ and $G_B$ with an arbitrary free-by-cyclic group.

\subsection{\texorpdfstring{Amalgams along $\langle t\rangle$}{Amalgams along <t>}}

\begin{lem}\label{lem:amalgam}
Let $\Lambda$, $\Lambda'$ and $K$ be finitely generated groups, each containing a fixed element $t$ of infinite order, and let
\[
\widehat G:=\Lambda*_{\langle t\rangle}K,\qquad \widehat G':=\Lambda'*_{\langle t\rangle}K .
\]
Suppose that $f\colon\Lambda\to\Lambda'$ is a bijective quasi-isometry with $f(1)=1$ and $f(at)=f(a)t$ for all $a\in\Lambda$. Then $\widehat G$ and $\widehat G'$ are quasi-isometric.
\end{lem}

\begin{proof}
Note that $f(at^j)=f(a)t^j$ for all $j\in\Z$, so $f$ maps each coset $a\langle t\rangle$ bijectively onto $f(a)\langle t\rangle$. Hence if $\mathcal T_\Lambda$ is a transversal of the left cosets of $\langle t\rangle$ in $\Lambda$ containing $1$, then so is $\mathcal T_{\Lambda'}:=f(\mathcal T_\Lambda)$ in $\Lambda'$. Fix also such a transversal $\mathcal T_K$ in $K$. Every element of $\widehat G$ has a unique normal form $x_1\cdots x_nt^j$, where the $x_i$ lie alternately in $\mathcal T_\Lambda\setminus\{1\}$ and $\mathcal T_K\setminus\{1\}$, and similarly for $\widehat G'$. Define $\Psi\colon\widehat G\to\widehat G'$ by replacing each syllable $x_i\in\mathcal T_\Lambda$ with $f(x_i)$. By uniqueness of normal forms, $\Psi$ is a bijection, and $\Psi^{-1}$ is the map obtained in the same way from $f^{-1}$, which satisfies the same hypotheses.

Write $g\in\widehat G$ as $g=Ph$ with $h\in\Lambda$, where $P=x_1\cdots x_m$ is a product of syllables as above with $m\ge0$ and $x_m\in\mathcal T_K$ if $m\ge1$. If $m=0$, then $P=1$ and $g=h\in\Lambda$. Writing $h=yt^j$ with $y\in\mathcal T_\Lambda$, the normal form of $g$ is $Pyt^j$ or $Pt^j$, so $\Psi(Ph)=\Psi(P)f(h)$. Similarly, writing $g=Qk$ with $k\in K$ and $Q$ empty or ending in $\mathcal T_\Lambda$, we get $\Psi(Qk)=\Psi(Q)k$. Fix finite generating sets $S_\Lambda$, $S_{\Lambda'}$ and $S_K$, and use $S_\Lambda\cup S_K$ and $S_{\Lambda'}\cup S_K$ for $\widehat G$ and $\widehat G'$. For $b\in S_\Lambda^{\pm1}$ we obtain $\Psi(g)^{-1}\Psi(gb)=f(h)^{-1}f(hb)$, whose length is at most
\[
L:=\sup\big\{d_{\Lambda'}(f(a),f(ab))\mid a\in\Lambda,\ b\in S_\Lambda^{\pm1}\big\}<\infty .
\]
For $b\in S_K^{\pm1}$ we obtain $\Psi(g)^{-1}\Psi(gb)=b$. Hence $\Psi$ is $\max\{L,1\}$-Lipschitz. By symmetry, $\Psi^{-1}$ is Lipschitz, so $\Psi$ is a quasi-isometry.
\end{proof}

\subsection{Free products of automorphisms}

\begin{lem}\label{lem:free-product}
Let $F_1$ and $F_2$ be finitely generated free groups, let $\varphi_1\in\operatorname{Aut}(F_1)$ and $\psi\in\operatorname{Aut}(F_2)$, and equip $F_1*F_2$ with the union of bases of $F_1$ and $F_2$.
\begin{enumerate}
\item\label{fp:1}
There is an isomorphism
\[
(F_1*F_2)\rtimes_{\varphi_1*\psi}\langle t\rangle
\cong
\big(F_1\rtimes_{\varphi_1}\langle t\rangle\big)
*_{\langle t\rangle}
\big(F_2\rtimes_{\psi}\langle t\rangle\big).
\]
\item\label{fp:2}
If $w=s_1\cdots s_m$ is the reduced free product decomposition of $w\in F_1*F_2$, then for every $n\geq0$,
\[
|(\varphi_1*\psi)^n(w)|
=
\sum_{s_j\in F_1}|\varphi_1^n(s_j)|
+
\sum_{s_j\in F_2}|\psi^n(s_j)|.
\]
\end{enumerate}
\end{lem}

\begin{proof}
For \ref{fp:1}, both groups have the presentation $\langle\mathcal F_1,\mathcal F_2,t\mid tbt^{-1}=\varphi_1(b),\ tb't^{-1}=\psi(b')\rangle$, where $\mathcal F_i$ is a basis of $F_i$, $b\in\mathcal F_1$ and $b'\in\mathcal F_2$.

For \ref{fp:2}, $(\varphi_1*\psi)^n(w)=s'_1\cdots s'_m$, where $s'_j$ is $\varphi_1^n(s_j)$ or $\psi^n(s_j)$ according as $s_j\in F_1$ or $F_2$. This is again a reduced free product decomposition, since automorphisms of the factors send nontrivial elements to nontrivial elements. The claim follows, since the length of such a product is the sum of the lengths of its syllables.
\end{proof}

\section{A fiber-preserving quasi-isometry}\label{sec:shear}

In this section we construct a quasi-isometry $G_{A_1}\to G_B$ satisfying the hypotheses of Lemma~\ref{lem:amalgam}. We use a criterion of Cashen and Martin (Lemma~\ref{lem:assembly}), which requires an isomorphism between the Bass–Serre trees together with uniformly quasi-isometric vertex maps that agree along edge spaces up to uniformly bounded error.

By Definition~\ref{defn:GA}, for every $v\in\Z^2$ we have
\begin{align}
s^{-1}\pi_c(v)\,s&=\pi_x\big(A_1^{-1}v\big)&&\text{in }G_{A_1},\label{eq:conj-G1}\\
s^{-1}\pi_c(v)\,s&=\pi_x\big(B^{-1}v\big)&&\text{in }G_{B}.\label{eq:conj-GB}
\end{align}
Explicitly, $s^{-1}c^\theta t^\sigma s$ equals $x^{\theta+\sigma}t^{\sigma}$ in $G_{A_1}$ and $x^{2\theta+\sigma}t^{\theta+\sigma}$ in $G_B$. In particular, $s(xt)s^{-1}=t$ and $s(x^2t)s^{-1}=c$ in $G_B$.

\subsection{Cayley graphs as trees of spaces}\label{subsec:trees}

Let $S:=\{b_1,b_2,x,t,s\}$, which generates both $G_{A_1}$ and $G_B$, and denote the corresponding word metrics by $d_1$ and $d_B$. We write $G$ for either group and $T$ for its Bass--Serre tree, with vertices $gV$ and edges $gP_c$ as in Section~\ref{sec:proof}.

To distinguish cosets as points of $T$ from cosets as subsets of $G$, we write $X_y:=gV\subset G$ for the \emph{vertex space} of a vertex $y=gV$, and $X_E:=gP_c\subset G$ for the \emph{edge space} of an edge $E=gP_c$. For $Y\subset G$ and $h\in G$, let $Yh$ denote the right translate. The endpoints of $E=gP_c$ are
\[
E_-:=gV\qquad\text{and}\qquad E_+:=gsV,
\]
characterized by $X_E\subset X_{E_-}$ and $X_Es : = gP_{c} s = gs P_x\subset X_{E_+}$. Each $h\in G$ lies in a unique edge space, namely $X_{hP_c}$. In the Cayley graph, the $s$-edge at $h\in X_E$ joins $h$ to $hs\in X_Es$, and all other edges lie in vertex spaces.

Equip $V$ with the word metric for $\{b_1,b_2,x,t\}$, so that $d_V(wt^m,w't^{m'})=|w^{-1}w'|+|m-m'|$, where $|\cdot|$ is word length in $F_V$. For a vertex $y=gV$, the \emph{intrinsic metric} on $X_y$ is $d_y(gv,gv'):=d_V(v,v')$. It is well defined since $d_V$ is left-invariant, and $d_G\leq d_y$ on $X_y$.

The following lemma is a special case of \cite[Corollary~2.16]{CM17}.

\begin{lem}\label{lem:assembly}
Let $T_1$ and $T_B$ be the Bass--Serre trees of $G_{A_1}$ and $G_B$, let $\iota\colon T_1\to T_B$ be a tree isomorphism with $\iota(E)_\pm=\iota(E_\pm)$ for every edge $E$, and let $f_y\colon X_y\to X_{\iota(y)}$ be a bijection for every vertex $y$ of $T_1$. Suppose that there is $C\geq1$ such that
\begin{enumerate}
\item\label{ass:a} each $f_y$ is a $(C,C)$-quasi-isometry with respect to $d_y$ and $d_{\iota(y)}$, and
\item\label{ass:b} for every edge $E$, $f_{E_-}$ restricts to a bijection $X_E\to X_{\iota(E)}$, and
\[
d_{\iota(E_+)}\big(f_{E_+}(es),f_{E_-}(e)s\big)\leq C
\qquad\text{for every }e\in X_E.
\]
\end{enumerate}
Then the bijection $f\colon G_{A_1}\to G_B$ given by $f|_{X_y}=f_y$ is a quasi-isometry.
\end{lem}

\subsection{The obstruction and the shearing quasimorphism}\label{subsec:obstruction}

We first explain why condition~\ref{ass:b} of Lemma~\ref{lem:assembly} is not automatic. By \eqref{eq:conj-G1} and \eqref{eq:conj-GB}, the two gluings differ by
\[
B^{-1}-A_1^{-1}=\begin{pmatrix}1&0\\1&0\end{pmatrix}.
\]
Fix vertices $y=gV$ of $T_1$ and $y'=g'V$ of $T_B$, and consider a map $X_y\to X_{y'}$ of the form $gwt^m\mapsto g'wt^{m+h(w)}$, where $w\in F_V$, $m\in\Z$ and $h\colon F_V\to\Z$. It satisfies condition~\ref{ass:a} of Lemma~\ref{lem:assembly} if and only if $|h(wb)-h(w)|$ is uniformly bounded for $w\in F_V$ and $b\in\{b_1,b_2,x\}^{\pm1}$.

Let $E=guP_c$ be an edge with $E_-=y$, and let $e=gu\,\pi_c(v)\in X_E$ with $v=\binom{\theta}{\sigma}$. Then $es=gus\,\pi_x(A_1^{-1}v)$ in $G_{A_1}$. Since $B^{-1}\binom01=\binom11$, the image of $e$, translated by $s$ in $G_B$, is
\[
g'us\,\pi_x\Big(B^{-1}v+h(uc^\theta)\tbinom{1}{1}\Big).
\]
We compare it with $g'us\,\pi_x(A_1^{-1}v)\,(xt)^k$, where $k\in\Z$ is an integer, depending only on $E$, by which we may translate the vertex map at $E_+$. The two elements differ by $(xt)^{h(uc^\theta)+\theta-k}$, of length $2|h(uc^\theta)+\theta-k|$. Taking $\theta=0$ forces $k$ to be close to $h(u)$. The same computation at the edges $E$ with $E_+=y$, which carry no shear, gives a condition along the cosets $u\langle x\rangle$. Hence we need a function $h\colon F_V\to\Z$ and a constant $C\geq0$ such that
\begin{equation}\label{eq:requirements}
|h(uc^\theta)-h(u)+\theta|\le C,\qquad
|h(ux^n)-h(u)|\le C,\qquad
|h(wb)-h(w)|\le C
\end{equation}
for all $u,w\in F_V$, all $\theta,n\in\Z$, and every $b\in\{b_1,b_2,x\}^{\pm1}$. 

No homomorphism $F_V\to\R$ satisfies the first condition, since it vanishes on $c=[b_1,b_2]$.  However, there are quasimorphisms satisfying it. We
recall that $\rho\colon G\to\R$ is a \emph{quasimorphism} if its \emph{defect} $D(\rho):=\sup_{g,h\in G}|\rho(gh)-\rho(g)-\rho(h)|$ is finite, and is \emph{homogeneous} if $\rho(g^n)=n\rho(g)$ for all $g\in G$ and $n\in\Z$. If $\rho$ is a quasimorphism, then $q(g):=\lim_{n\to\infty}\rho(g^n)/n$ defines a homogeneous quasimorphism.

\begin{lem}\label{lem:qm}
There exists a homogeneous quasimorphism $\rho\colon F_V\to\R$ such that $\rho(c)=-1$ and $\rho(x)=0$.
\end{lem}

\begin{proof}
Let $a:=[b_1,b_2]\in F(b_1,b_2)$. Since $\mathrm{scl}(a)=1/2$ \cite[Example~2.100]{Cal09}, Bavard duality \cite{Bav91}, \cite[Theorem~2.70]{Cal09} gives a homogeneous quasimorphism $\rho_0\colon F(b_1,b_2)\to\R$ with $\rho_0(a)\neq0$. Let $r\colon F_V\to F(b_1,b_2)$ be the retraction with $r(x)=1$. Then $\rho:=-\rho_0\circ r/\rho_0(a)$ is a homogeneous quasimorphism with $\rho(c)=-1$ and $\rho(x)=0$.
\end{proof}

Fix such a quasimorphism $\rho$, with defect $D$. By homogeneity, for all $u\in F_V$ and $n\in\Z$,
\begin{equation}\label{eq:qm-props}
\begin{gathered}
\rho(1)=0,\qquad
\rho(x^n)=0,\qquad
\rho(c^n)=-n,\\
|\rho(uc^n)-\rho(u)+n|\leq D,\qquad
|\rho(ux^n)-\rho(u)|\leq D.
\end{gathered}
\end{equation}
Since moreover $|\rho(wb)-\rho(w)|\le|\rho(b)|+D$ for every generator $b$, the floor function $h(w):=\fl{\rho(w)}$ satisfies \eqref{eq:requirements} with $C:=D+1+\max\{|\rho(b_1)|,|\rho(b_2)|\}$.

\subsection{Shear maps}\label{subsec:shear}

Throughout, $\rho$ and $D$ are as above. Let
\[
M:=2+D+\max\{|\rho(b_1)|,|\rho(b_2)|\}.
\]
Every element of a vertex space $X_y=gV$ can be written uniquely as $g\,w\,t^m$ with $w\in F_V$ and $m\in\Z$.

\begin{defn}\label{defn:shear}
A \emph{datum} is a triple $\delta=(g,g',\kappa)\in G_{A_1}\times G_B\times\R$, said to go \emph{from} the vertex $y=gV$ of $T_1$ \emph{to} the vertex $y'=g'V$ of $T_B$. Its \emph{shear map} $F_\delta\colon X_y\to X_{y'}$ is
\begin{equation}\label{eq:vertex-map}
F_\delta\big(g\,w\,t^m\big)
:=g'\,w\,t^{\,m+\fl{\rho(w)+\kappa}}
\qquad(w\in F_V,\ m\in\Z).
\end{equation}
\end{defn}

 The next lemma shows that shear maps satisfy condition~\ref{ass:a} of Lemma~\ref{lem:assembly} and map edge spaces onto edge spaces.

\begin{lem}\label{lem:shear}
Let $\delta=(g,g',\kappa)$ be a datum from $y=gV$ to $y'=g'V$.
\begin{enumerate}
\item\label{shear:1} $F_\delta$ is a bijection $X_y\to X_{y'}$, and $F_\delta(ht)=F_\delta(h)t$ for every $h\in X_y$.
\item\label{shear:2} $F_\delta$ is an $(M,0)$-quasi-isometry with respect to $d_y$ and $d_{y'}$.
\item\label{shear:3} For every $u\in F_V$, $F_\delta$ maps $guP_c$ onto $g'uP_c$ and $guP_x$ onto $g'uP_x$.
\end{enumerate}
\end{lem}

\begin{proof}
\ref{shear:1} The inverse of $F_\delta$ is $g'\,w\,t^{m}\mapsto g\,w\,t^{\,m-\fl{\rho(w)+\kappa}}$, and $h$ and $ht$ have the same $F_V$-coordinate.

\ref{shear:2} Let $h=gwt^m$. For $b\in\{b_1,b_2,x\}^{\pm1}$ we have $hb=g(wb)t^m$, so the defect inequality and $\rho(x)=0$ give
\[
d_{y'}\big(F_\delta(h),F_\delta(hb)\big)\le 1+\big|\fl{\rho(wb)+\kappa}-\fl{\rho(w)+\kappa}\big|\le 2+|\rho(b)|+D\le M.
\]
For $b=t^{\pm1}$ the distance is $1$ by \ref{shear:1}. The same bounds hold for $F_\delta^{-1}$, so $F_\delta$ is $M$-bi-Lipschitz.

\ref{shear:3} $F_\delta$ maps $guc^\theta t^\sigma$ to $g'uc^\theta t^{\sigma+\fl{\rho(uc^\theta)+\kappa}}$, which for fixed $\theta$ is a bijection in $\sigma$. The same holds for $guP_x$.
\end{proof}

 Let $\delta=(g,g',\kappa)$ be a datum from $y=gV$ to $y'=g'V$. The edges of $T_1$ at $y$ are the edges $guP_c$, with $E_-=y$, and $gus^{-1}P_c$, with $E_+=y$, where $u\in F_V$, and similarly at $y'$. Define
\begin{equation}\label{eq:iota-delta}
\iota_\delta(guP_c):=g'uP_c,
\qquad
\iota_\delta(gus^{-1}P_c):=g'us^{-1}P_c
\qquad(u\in F_V).
\end{equation}
This is a well-defined bijection from the edges at $y$ to the edges at $y'$, since $F_V\cap P_c=\langle c\rangle$ and $F_V\cap s^{-1}P_cs=\langle x\rangle$ in both groups. It sends edges with $E_-=y$ to edges with $E_-=y'$, and edges with $E_+=y$ to edges with $E_+=y'$. By Lemma~\ref{lem:shear}\ref{shear:3}, $F_\delta(X_E)=X_{\iota_\delta(E)}$ if $E_-=y$, and $F_\delta(X_Es)=X_{\iota_\delta(E)}s$ if $E_+=y$.

Since $B=\tau A_1$, we have $B^{-1}\tau=A_1^{-1}$, so \eqref{eq:conj-G1} and \eqref{eq:conj-GB} give
\begin{equation}\label{eq:key}
s^{-1}\tau(p)\,s=s^{-1}p\,s\qquad(p\in P_c),
\end{equation}
where the left side is computed in $G_B$ and the right side in $G_{A_1}$. 

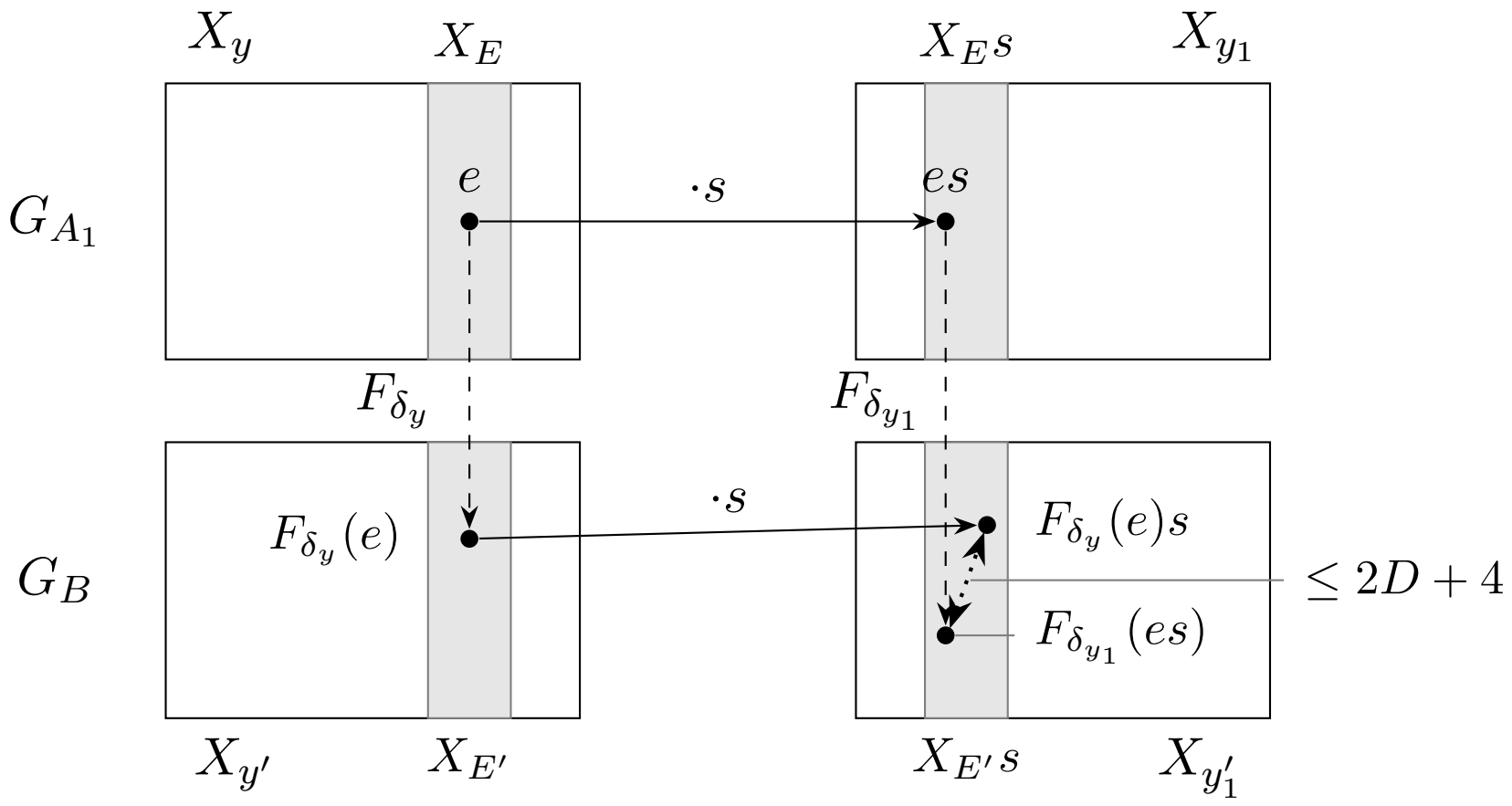
\begin{figure}[ht]
\centering
\begin{tikzpicture}[>=Stealth,
  pt/.style={circle,fill,inner sep=1.3pt},
  strip/.style={fill=gray!20,draw=gray}]
  \node[font=\small] at (-0.8,3.6) {$G_{A_1}$};
  \draw (0,2.6) rectangle (3,4.6);
  \draw (5,2.6) rectangle (8,4.6);
  \draw[strip] (1.9,2.6) rectangle (2.5,4.6);
  \draw[strip] (5.5,2.6) rectangle (6.1,4.6);
  \node[font=\small,above] at (0.4,4.6) {$X_y$};
  \node[font=\small,above] at (7.6,4.6) {$X_{y_1}$};
  \node[font=\footnotesize,above] at (2.2,4.6) {$X_E$};
  \node[font=\footnotesize,above] at (5.8,4.6) {$X_Es$};
  \node[font=\small] at (-0.8,1) {$G_B$};
  \draw (0,0) rectangle (3,2);
  \draw (5,0) rectangle (8,2);
  \draw[strip] (1.9,0) rectangle (2.5,2);
  \draw[strip] (5.5,0) rectangle (6.1,2);
  \node[font=\small,below] at (0.5,0) {$X_{y'}$};
  \node[font=\small,below] at (7.5,0) {$X_{y'_1}$};
  \node[font=\footnotesize,below] at (2.2,0) {$X_{E'}$};
  \node[font=\footnotesize,below] at (5.8,0) {$X_{E'}s$};
  \node[pt,label={[font=\small]above:$e$}] (e) at (2.2,3.6) {};
  \node[pt,label={[font=\small]above:$es$}] (es) at (5.65,3.6) {};
  \node[pt] (Fe) at (2.2,1.3) {};
  \node[font=\footnotesize,anchor=east] at (1.85,1.3) {$F_{\delta_y}(e)$};
  \node[pt] (Fes) at (5.95,1.4) {};
  \node[pt] (Fes2) at (5.65,0.6) {};
  \node[font=\footnotesize,anchor=west] at (6.15,1.4) {$F_{\delta_y}(e)s$};
  \node[font=\footnotesize,anchor=west] at (6.15,0.6) {$F_{\delta_{y_1}}(es)$};
  \draw[gray] (6.15,0.6) -- (5.72,0.6);
  \draw[->] (e) -- node[above,font=\small]{$\cdot s$} (es);
  \draw[->] (Fe) -- node[above,font=\small]{$\cdot s$} (Fes);
  \draw[->,dashed] (e) -- (Fe);
  \draw[->,dashed] (es) -- (Fes2);
  \node[font=\small] at (1.65,2.3) {$F_{\delta_y}$};
  \node[font=\small] at (5.15,2.3) {$F_{\delta_{y_1}}$};
  \draw[<->,dotted,thick] (5.68,0.65) -- (5.93,1.35);
  \node[font=\footnotesize,anchor=west] at (8.1,1.0) {$\le 2D+4$};
  \draw[gray] (8.1,1.0) -- (5.83,1.0);
\end{tikzpicture}
\caption{The estimate of Lemma~\ref{lem:propagation}\ref{propag:2} when $y=E_-$, where $E'=\iota_{\delta_y}(E)$. The shaded strips are edge spaces, the vertical direction in each vertex space is the fiber $\langle t\rangle$, and the two ways around the square differ by a bounded amount. When $y=E_+$, the roles of $y$ and $y_1$ are exchanged.}
\label{fig:propagation}
\end{figure}

From now on we fix the root $y_0:=V$ of $T_1$. The \emph{level} of a vertex of $T_1$ is its distance from $y_0$, and every vertex of level $n+1$ has a unique neighbour of level $n$, its \emph{parent}. The next lemma, illustrated in Figure~\ref{fig:propagation}, extends a datum at a vertex to data at its children.

\begin{lem}\label{lem:propagation}
Let $y$ be a vertex of $T_1$ at level $n$, let $\delta_y$ be a datum from $y$ to a vertex $y'$ of $T_B$, and let $y_1$ be a vertex at level $n+1$ adjacent to $y$. Let $E$ be the edge joining $y$ and $y_1$, and let $y'_1$ be the endpoint of $\iota_{\delta_y}(E)$ other than $y'$. Then there is a datum $\delta_{y_1}$ from $y_1$ to $y'_1$ such that
\begin{enumerate}
\item\label{propag:1} $\iota_{\delta_{y_1}}(E)=\iota_{\delta_y}(E)$, and
\item\label{propag:2} for every $e\in X_E$,
\[
\begin{aligned}
d\big(F_{\delta_{y_1}}(es),\,F_{\delta_y}(e)s\big)&\le 2D+4 &&\text{if } y=E_-,\\
d\big(F_{\delta_y}(es),\,F_{\delta_{y_1}}(e)s\big)&\le 2D+4 &&\text{if } y=E_+,
\end{aligned}
\]
where $d$ is the intrinsic metric of $X_{\iota_{\delta_y}(E)_+}$.
\end{enumerate}
\end{lem}

\begin{proof}
Write $\delta_y=(g,g',\kappa)$, and for $v=\binom{\theta}{\sigma}\in\Z^2$ let $p:=\pi_c(v)$. Note that $\tau v=\binom{\theta}{\sigma-\theta}$.

\emph{Case 1. $y=E_-$.} Write $E=guP_c$ with $u\in F_V$, so that $y_1=gusV$ and $y'_1=g'usV$ by \eqref{eq:iota-delta}. Let $R:=\rho(u)+\kappa$ and
\[
\delta_{y_1}:=\big(gus,\ g'us\,x^{\fl{R}},\ R\big).
\]
Since $sxs^{-1}\in P_c$ in $G_B$, we have $\iota_{\delta_{y_1}}(E)=g'us\,x^{\fl R}s^{-1}P_c=g'uP_c=\iota_{\delta_y}(E)$.

Let $e=gup\in X_E$, and set $\nu:=\fl{\rho(uc^\theta)+\kappa}+\theta$, so that $|\nu-\fl{R}|\le D+1$ by \eqref{eq:qm-props}. Then $F_{\delta_y}(e)=g'u\,\pi_c\big(\tau v+\nu\binom01\big)$, so by \eqref{eq:conj-GB} and \eqref{eq:key},
\[
F_{\delta_y}(e)s=g'us\,\pi_x\Big(A_1^{-1}v+\nu\tbinom{1}{1}\Big).
\]
On the other hand, $es=gus\,\pi_x(A_1^{-1}v)$ by \eqref{eq:conj-G1}, and $\rho$ vanishes on $\langle x\rangle$, so
\[
F_{\delta_{y_1}}(es)=g'us\,\pi_x\Big(A_1^{-1}v+\fl{R}\tbinom{1}{1}\Big).
\]
These differ by $(xt)^{\nu-\fl{R}}$, which has length at most $2D+2$.

\emph{Case 2. $y=E_+$.} Write $E=gus^{-1}P_c$ with $u\in F_V$, so that $y_1=gus^{-1}V$ and $y'_1=g'us^{-1}V$. Let $R:=\rho(u)+\kappa$ and
\[
\delta_{y_1}:=\big(gus^{-1},\ g'us^{-1}c^{\fl{-R}},\ 2R\big).
\]
Then $\iota_{\delta_{y_1}}(E)=g'us^{-1}c^{\fl{-R}}P_c=g'us^{-1}P_c=\iota_{\delta_y}(E)$.

Let $e=gus^{-1}p\in X_E$. Then $es=gu\,\pi_x(A_1^{-1}v)$, and with $\nu:=\fl{\rho(ux^{\theta+\sigma})+\kappa}$, so that $|\nu-\fl{R}|\le D+1$ by \eqref{eq:qm-props},
\[
F_{\delta_y}(es)=g'u\,\pi_x\Big(A_1^{-1}v+\nu\tbinom{0}{1}\Big).
\]
Since $\rho(c^\theta)=-\theta$, we have $F_{\delta_{y_1}}(e)=g'us^{-1}\pi_c(\tau v+\omega)$ with $\omega:=\binom{\fl{-R}}{\fl{2R}}$, so by \eqref{eq:conj-GB} and \eqref{eq:key},
\[
F_{\delta_{y_1}}(e)s=g'u\,\pi_x\big(A_1^{-1}v+B^{-1}\omega\big),
\qquad
B^{-1}\omega=\binom{2\fl{-R}+\fl{2R}}{\fl{-R}+\fl{2R}}.
\]
Here $2\fl{-R}+\fl{2R}\in\{0,-1,-2\}$ and $\fl{-R}+\fl{2R}\in\{\fl{R}-1,\fl{R}\}$, rounding $B^{-1}\binom{-R}{2R}=\binom{0}{R}$. Hence the two elements differ by $x^at^b$ with $|a|\le2$ and $|b|\le D+2$, and their distance is at most $D+4\le 2D+4$.
\end{proof}

\begin{prop}\label{prop:equivariant}
There is a bijection $f\colon G_{A_1}\to G_B$ such that
\begin{enumerate}
\item\label{equiv:1} $f$ is a quasi-isometry,
\item\label{equiv:2} $f(1)=1$, and
\item\label{equiv:3} $f(ht)=f(h)\,t$ for every $h\in G_{A_1}$.
\end{enumerate}
\end{prop}

By \ref{equiv:3}, $f(ht^j)=f(h)\,t^j$ for all $j\in\Z$, so $f$ maps each coset $h\langle t\rangle$ onto $f(h)\langle t\rangle$ by a translation. The inverse $f^{-1}$ has the same three properties.

\begin{proof}
We choose, by induction on the level, a vertex $\iota(y)$ of $T_B$ and a datum $\delta_y$ from $y$ to $\iota(y)$ for every vertex $y$ of $T_1$, and an edge $\iota(E)$ of $T_B$ for every edge $E$ of $T_1$. Set $\iota(y_0):=V$ and $\delta_{y_0}:=(1,1,0)$. If $y_1$ has level $n+1$, parent $y$ and $E$ is the edge joining them, set $\iota(E):=\iota_{\delta_y}(E)$, let $\iota(y_1)$ be the other endpoint of $\iota(E)$, and let $\delta_{y_1}$ be the datum given by Lemma~\ref{lem:propagation}.

By construction, $\iota$ is a morphism of trees with $\iota(E)_\pm=\iota(E_\pm)$. At every vertex $y$, $\iota$ agrees with $\iota_{\delta_y}$ on the edges to the next level by definition, and on the edge to the parent $p$ by Lemma~\ref{lem:propagation}\ref{propag:1}, since $\iota_{\delta_p}(E)=\iota_{\delta_y}(E)$. Hence $\iota$ is bijective on the star of every vertex, and therefore an isomorphism.

Let $f$ be the bijection with $f|_{X_y}=F_{\delta_y}$. We apply Lemma~\ref{lem:assembly} with $C:=M+2D+4$. Condition~\ref{ass:a} holds by Lemma~\ref{lem:shear}\ref{shear:2}. For condition~\ref{ass:b}, let $E$ join $y$ to its parent $p$. Since $\iota(E)=\iota_{\delta_{E_-}}(E)$, the map $F_{\delta_{E_-}}$ maps $X_E$ onto $X_{\iota(E)}$, and the estimate is Lemma~\ref{lem:propagation}\ref{propag:2} applied to $p$ and $y$. This proves \ref{equiv:1}.

Finally, $f(1)=F_{\delta_{y_0}}(1)=t^{\fl{\rho(1)}}=1$, and \ref{equiv:3} follows from Lemma~\ref{lem:shear}\ref{shear:1}, since $h$ and $ht$ lie in the same vertex space.
\end{proof}


\section{\texorpdfstring{Proof of Theorem~\ref{thm:main}}{Proof of Theorem 1.1}}
\label{sec:growth}

We amalgamate $G_{A_1}$ with an arbitrary free-by-cyclic group $K$ along $\langle t\rangle$, and then replace $G_{A_1}$ by $G_B$. By Proposition~\ref{prop:equivariant} and Lemma~\ref{lem:amalgam}, the quasi-isometry type does not change.

\begin{cor}\label{cor:main2}
Let $K=F_K\rtimes_\psi\langle t\rangle$ be a free-by-cyclic group, and set
\[
\widehat G:=G_{A_1}*_{\langle t\rangle}K,
\qquad
\widehat G':=G_B*_{\langle t\rangle}K.
\]
\begin{enumerate}
\item\label{cor:main2:1}
$\widehat G$ is the mapping torus of $\varphi_1*\psi\in\operatorname{Aut}(F(b_1,b_2,s)*F_K)$.
\item\label{cor:main2:2}
$\widehat G'$ is finitely presented, torsion-free, and quasi-isometric to $\widehat G$.
\item\label{cor:main2:3}
No finite-index subgroup of $\widehat G'$ is isomorphic to $L\rtimes\Z$ with $L$ free. In particular, $\widehat G'$ is not virtually isomorphic to any free-by-cyclic group.
\end{enumerate}
\end{cor}

\begin{proof}
\ref{cor:main2:1} follows from Lemma~\ref{lem:free-product}\ref{fp:1}, applied with $F_1=F(b_1,b_2,s)$, with $\varphi_1$ as in Proposition~\ref{prop:Gk}, and with $F_2=F_K$.

\ref{cor:main2:2} As an amalgam of finitely presented torsion-free groups along $\Z$, the group $\widehat G'$ is finitely presented and torsion-free. Here $t$ is the fiber of $V$ in $G_{A_1}$ and in $G_B$, and the stable letter of $K$. Hence Lemma~\ref{lem:amalgam}, applied to the bijection $f\colon G_{A_1}\to G_B$ of Proposition~\ref{prop:equivariant}, shows that $\widehat G$ and $\widehat G'$ are quasi-isometric.

\ref{cor:main2:3} Let $H\le\widehat G'$ have finite index and let $\phi\colon H\to\R$ be a homomorphism. Since $H\cap G_B$ has finite index in $G_B$, Lemmas~\ref{lem:dominant} and~\ref{lem:Z2-kernel} give a subgroup $\Z^2\le\ker(\phi|_{H\cap G_B})\le\ker\phi$. Hence $\ker\phi$ is never free, which gives the first assertion. The second follows from Lemma~\ref{lem:no-fbc}.
\end{proof}

\begin{proof}[Proof of Theorem~\ref{thm:main}]
For $d\ge1$, let $\psi$ be the automorphism of $F_K=F(y_0,\dots,y_d)$ given by $y_0\mapsto y_0$ and $y_i\mapsto y_iy_{i-1}$ for $1\le i\le d$. For the exponential case, let $\psi$ be the automorphism of $F_K=F(y_1,y_2)$ given by $y_1\mapsto y_1y_2$ and $y_2\mapsto y_1$. Let $K=F_K\rtimes_\psi\langle t\rangle$. By Corollary~\ref{cor:main2}, it remains to compute the growth of $\Phi:=\varphi_1*\psi$. We use the basis $\{b_1,b_2,s\}\cup\{y_i\}$ and write $\| w \|$ for the cyclically reduced length, so $\|w\|\le|w|$. Since $\varphi_1$ fixes $b_1,b_2$ and $\varphi_1^n(s)=c^ns$, we have $|\varphi_1^n(w)|\le(4n+1)|w|$.

In the polynomial case, $\psi^n(y_i)$ is a positive word of length $L_i(n):=\sum_{j=0}^{i}\binom nj$, since $L_i(n+1)=L_i(n)+L_{i-1}(n)$. Hence $|\psi^n(w)|\le(n+1)^d|w|$, and Lemma~\ref{lem:free-product}\ref{fp:2} gives $\|\Phi^n(w)\|\le|\Phi^n(w)|\le4(n+1)^d|w|$. Conversely, $\Phi^n(y_d)=\psi^n(y_d)$ is positive, hence cyclically reduced, of length at least $\binom nd$. So $\Phi$ grows polynomially of degree $d$.

In the exponential case, $\Phi^n(y_1)=\psi^n(y_1)$ is a positive word of length $F_{n+2}$, where $F_1=F_2=1$ are the first Fibonacci numbers. So $\Phi$ grows exponentially.
\end{proof}


\section*{Tool use}

The counterexample in the linear case (Section~\ref{sec:proof}) was found by the author. The extension to monodromy growing polynomially of degree $d>1$ or exponentially was obtained with the assistance of Claude (Anthropic). More precisely, the strategy of constructing a fiber-preserving quasi-isometry by means of the criterion of Cashen and Martin was proposed by the author, while the detailed construction and computations in Section~\ref{sec:shear} were carried out with the assistance of Claude. In addition, Claude was used to revise the English exposition, to shorten and restructure proofs, and to draft the TikZ figures. The author checked every argument and computation, and takes full responsibility for the content of the paper.

\end{document}